\documentclass[11pt,a4paper]{article}
\usepackage{graphicx}
\usepackage{epstopdf}
\usepackage{amsfonts}
\usepackage{amssymb}
\usepackage{enumerate}
\usepackage{mathrsfs}
\usepackage{longtable}
\usepackage{amsmath}
\usepackage{booktabs}
\usepackage{caption}
\usepackage{framed}
\usepackage{epsf,epsfig,amsgen,indentfirst}
\usepackage{amstext,amsbsy,amsopn,amsthm,bbding,wasysym}
\usepackage{multicol,mathdots}
\usepackage{setspace}
\usepackage{float}
\usepackage[noadjust]{cite}
\usepackage{listings}

\newcommand{\safeincludegraphics}[2][]{%
  \IfFileExists{#2}{\includegraphics[#1]{#2}}{%
    \fbox{\parbox[c][3cm][c]{0.65\textwidth}{\centering Missing figure file: \texttt{#2}}}%
  }%
}

\allowdisplaybreaks

\begin{document}

\theoremstyle{plain}
\newtheorem{theorem}{Theorem}[section]
\newtheorem{cor}[theorem]{Corollary}
\newtheorem{lemma}[theorem]{Lemma}
\newtheorem{corollary}[theorem]{Corollary}
\newtheorem{prop}[theorem]{Proposition}
\newtheorem{defi}[theorem]{Definition}
\newtheorem{definition}[theorem]{Definition}
\newtheorem{property}[theorem]{Property}
\newtheorem{remark}[theorem]{Remark}
\newtheorem{example}[theorem]{Example}
\newtheorem{Problem}{Problem}

\renewcommand{\proofname}{\bf Proof}
\renewcommand{\figurename}{Figure}
\renewcommand\refname{\centering References}
\newcommand{\upcite}[1]{\textsuperscript{\textsuperscript{\cite{#1}}}}

\allowdisplaybreaks
\baselineskip 15pt
\renewcommand{\baselinestretch}{1.2}

\title{\LARGE \textbf{Some problems on (0,1)-matrices with restricted permanental minors\thanks{ supported by NSFC (No. 12261071), NSF of Qinghai Province (No. 2025-ZJ-902T).} }}
\author{Tingzeng Wu$^{a,b}$\thanks{{Corresponding author.\newline
\emph{E-mail addresses}: mathtzwu@163.com, 3423613104@qq.com, a3566293588@163.com
}}, Yinjie Tang$^a$, Xiangshuai Dong$^c$ \\
{\small $^{a}$ School of Mathematics and Statistics, Qinghai Minzu University, }\\
{\small  Xining, Qinghai 810007, P.R.~China} \\
{\small $^{b}$ Qinghai Institute of Applied Mathematics,   Xining, Qinghai, 810007, P.R.~China}\\
{\small $^{c}$ School of Mathematical Sciences, Xiamen University,  }\\
{\small   Xiamen, Fujian 361005,  P.R.~China} \\
}
\date{}
\maketitle

\newenvironment{Abstract}{\list{}{\zihao{5} \rightmargin\leftmargin\parsep=0pt}
\item{\heiti Abstract：}}
{\endlist}

\noindent {\bf Abstract: }
Brualdi and Shader studied $(0,1)$-matrices with restricted permanental minors, characterized the structure of matrices whose permanental minors take values in prescribed sets of integers, and posed three open problems: whether a matrix satisfying certain conditions on its permanent and permanental minors can be contracted to the corresponding all-ones matrix; what the order of growth of the maximum number of distinct values of permanental minors of an $m\times m$ $(0,1)$-matrix is; and whether, for any given $(0,1)$-matrix, there exists a noncontractible $(0,1)$-matrix that has the same set of permanental minor values. This paper primarily addresses these three problems. First, we prove that every maximal sequence of contractions of a matrix satisfying the prescribed conditions on its permanent and permanental minors terminates at the corresponding all-ones matrix, thereby answering the first problem. Second, we prove that the maximum number of distinct values of permanental minors of an $m\times m$ $(0,1)$-matrix has quadratic order of growth, thereby answering the second problem. Finally, for the third problem, we give a counterexample and further establish a sufficient condition under which the answer to this problem is affirmative.
\smallskip



\section{Introduction}
Let~$Z=(z_{ij})$~be a~$(0,1)$-matrix of order~$m$. Its permanent is defined as
\[
\operatorname{per}Z=\sum z_{1i_1}z_{2i_2}\cdots z_{mi_m},
\]
where the sum is taken over all permutations~$(i_1,i_2,\ldots,i_m)$~of~$\{1,2,\ldots,m\}$. For a positive integer~$m$, let~$[m]=\{1,2,\ldots,m\}$. For any~$i,j\in[m]$, let~$Z(i,j)$~denote the submatrix of order~$m-1$ obtained from~$Z$~by deleting its~$i$th row and~$j$th column. The quantity~$\operatorname{per}Z(i,j)$~is called the permanental minor of~$Z$~at position~$(i,j)$. The above definitions also apply to general square matrices. For a~$(0,1)$-matrix~$Z$, its permanent is equal to the sum of the permanental minors corresponding to the nonzero entries in any row or column. Let
\[
M(Z)=\{\operatorname{per}Z(i,j):i,j\in[m]\}
\]
denote the set of permanental minors of~$Z$, where all positions of~$Z$~are considered, including those containing zero entries. Each distinct value is counted only once in the set~$M(Z)$, and the permanent of a matrix of order zero is defined to be~$1$. Valiant~\cite{valiant}~proved that computing the permanent of a~$(0,1)$-matrix is~$\#P$-complete.

Let~$J_m$~denote the all-ones matrix of order~$m$, and let~$I_m$~denote the identity matrix of order~$m$. If two matrices can be obtained from each other by independently permuting their rows and columns, they are said to be permutation equivalent, or simply equivalent. Suppose that~$z_{ij}=1$~and that row~$i$~and column~$j$~each contain exactly two~ones. Then there exist unique indices~$r\ne i$~and~$s\ne j$~such that~$z_{rj}=z_{is}=1$. If~$z_{rs}=0$, then~$Z$~is said to be contractible by the~$1$~in position~$(i,j)$. The operation of replacing the~$0$~in position~$(r,s)$~with~$1$~and then deleting row~$i$~and column~$j$~is called a contraction. The resulting matrix~$Z'$~of order~$m-1$~is called the matrix obtained from~$Z$~by contracting the~$1$~in position~$(i,j)$. After each contraction, the indices of the remaining rows and columns are kept unchanged. More generally, if~$Z'$~is obtained from~$Z$~by successively contracting several~ones, then~$Z'$~is called a contraction of~$Z$, and we say that~$Z$~is contractible to~$Z'$. If there is no position at which the above contraction can be performed, then~$Z$~is called a noncontractible matrix. Let~$Z=Z^{(0)}\to Z^{(1)}\to\cdots\to Z^{(t)}$, where each arrow represents one contraction. This sequence is called a contraction sequence of~$Z$~of length~$t$. If~$Z^{(t)}$~is noncontractible, then the sequence is called a maximal contraction sequence. In particular, if~$Z$~itself is noncontractible, then~$t=0$.

Let
\[
h(m)=\max\bigl\{|M(Z)|:Z\text{ is an }m\times m\ (0,1)\text{-matrix}\bigr\},
\]
that is, $h(m)$ is the maximum possible number of distinct values of permanental minors of an $m\times m$ $(0,1)$-matrix. For convenience, definitions and notation not given in this paper are taken from \cite{BrualdiShader1991}.

In 1975, Brualdi and Foregger~\cite{BrualdiForegger1975} studied~$(0,1)$-matrices all of whose permanental minors are equal to the same positive integer, and proposed the following classification conjecture: for~$m\geqslant2$, every matrix of order~$m$~satisfying this condition must be either the all-ones matrix~$J_m$~or permutation equivalent to~$I_m+P_m$, where~$P_m$~is the permutation matrix corresponding to an~$m$-cycle. In 1983, Bapat~\cite{bapat}~proved this conjecture. Later, Brualdi and Shader~\cite{BrualdiShader1991}~further studied~$(0,1)$-matrices with restricted permanental minors. They extended the condition that all permanental minors have the same positive value to the more general case in which the values of the permanental minors belong to a given finite set~$S$~of nonzero integers, and proved the following theorem:

\begin{theorem}[\cite{BrualdiShader1991}]
Let~$S$~be a finite set of nonzero integers. Then, up to contraction, there are only finitely many~$(0,1)$-matrices~$Z$~satisfying~$M(Z)\subseteq S$.
\end{theorem}

In addition, they studied the structures of matrices for~$S=\{1,c\}$~$(c\geqslant 2)$~and~$S=\{2,4\}$, respectively, and proved that there is no~$(0,1)$-matrix~$Z$~satisfying~$M(Z)\subseteq\{4,5\}$. Based on these results, they posed the following three open problems.

\begin{Problem}[\cite{BrualdiShader1991}]\label{prob2}
Suppose that~$n\geqslant4$. If a square~$(0,1)$-matrix~$Z$~satisfies
$$
\operatorname{per}Z=n!,\qquad M(Z)=\{(n-1)!,\,(n-1)(n-1)!\},
$$
is~$Z$~contractible to~$J_n$?
\end{Problem}

\begin{Problem}[\cite{BrualdiShader1991}]\label{prob4}
Determine the order of growth of~$h(m)$. Do there exist constants~$c,\varepsilon>0$~such that~$h(m)\geqslant cm^{1+\varepsilon}$? Does there exist a constant~$0<c<1$~such that~$h(m)\geqslant cm^2$?
\end{Problem}

\begin{Problem}[\cite{BrualdiShader1991}]\label{prob3}
If~$S=M(Z)$~for some square~$(0,1)$-matrix~$Z$, does there exist a noncontractible square~$(0,1)$-matrix~$\widetilde Z$~such that~$M(\widetilde Z)=S$?
\end{Problem}

The permanent plays an important role in combinatorial matrix theory, and many results have been obtained in recent years~\cite{Csikvari2017,AraujoBaloghWang2022,GutermanTaranin2018,WuDongLu2027,bru,6,7,8,9,11,Wu2026Book}. This paper focuses on the above open problems.

Brualdi and Shader~\cite{BrualdiShader1991}~proved that if~$A$~is obtained by reversing at least one contraction from~$J_n$, then~$\operatorname{per}A=n!$~and~$M(A)=\{(n-1)!,(n-1)(n-1)!\}$. In this paper, we relax the equality condition on the set of permanental minors to a set inclusion condition and prove that, for~$n\geqslant4$, every maximal contraction sequence of a matrix whose permanent and permanental minors satisfy the prescribed conditions terminates at~$J_n$. In particular, if both prescribed values of the permanental minors occur, then the matrix can be contracted to~$J_n$~by one or more contractions, thereby completely solving Problem~\ref{prob2}. The precise result is as follows.

\begin{theorem}\label{thm:1.2}
Let~$n\geqslant4$~be an integer and let~$Z$~be a~$(0,1)$-matrix of order~$m$. If
$$
\operatorname{per}Z=n!,\qquad M(Z)\subseteq\{(n-1)!,\,(n-1)(n-1)!\},
$$
then every maximal contraction sequence of~$Z$~terminates at~$J_n$~and has length~$m-n$. In particular, if
$$
M(Z)=\{(n-1)!,\,(n-1)(n-1)!\},
$$
then~$m>n$, and hence~$Z$~can be contracted to~$J_n$~by one or more contractions.
\end{theorem}

Regarding Problem~\ref{prob4}, Brualdi and Shader~\cite{BrualdiShader1991}~proved that~$h(m)\geqslant 2m-3$~by constructing a particular matrix, showing that~$h(m)$~grows at least linearly. Based on this result, we prove that the maximum number of distinct values of the permanental minors of a~$(0,1)$-matrix of order~$m$~has quadratic order of growth, thereby solving Problem~\ref{prob4}. The result is as follows.
\begin{theorem}\label{thm:1.3}
For every integer~$m\geqslant3$, we have
\[
\max\left\{
2m-3,\,
\left\lfloor\frac{(m-1)^2}{4}\right\rfloor+2
\right\}
\leqslant h(m)\leqslant m^2.
\]
In particular, $h(m)=\Theta(m^2)$, that is, $h(m)$ has quadratic order of growth.
\end{theorem}

Finally, for Problem~\ref{prob3}, we construct a $6\times 6$ $(0,1)$-matrix
\[
Z=
\begin{pmatrix}
1&1&0&0&0&0\\
1&1&1&0&0&0\\
0&0&1&1&0&0\\
0&1&0&1&1&1\\
0&0&1&1&1&0\\
1&0&0&0&0&1
\end{pmatrix}.
\]
A direct calculation gives
\[
\operatorname{per}Z=8,\qquad M(Z)=S=\{1,2,3,4,7\}.
\]
However, there is no noncontractible $(0,1)$-matrix $\widetilde{Z}$ such that $M(\widetilde{Z})=S$. This shows that the conclusion of Problem~\ref{prob3} does not hold in general for finite sets $S$. A detailed proof of this counterexample is given in~\ref{app:problem3}.
Furthermore, regarding Problem~\ref{prob3}, Brualdi and Shader~\cite{BrualdiShader1991} proved, by considering different cases, that the conclusion of Problem~\ref{prob3} holds when $S=\{1,c\}$ ($c\geqslant2$) or $S=\{2,4\}$. In this paper, by combining the permanent of~$Z$~with the set of its permanental-minor values, we establish another sufficient condition under which the conclusion of Problem~\ref{prob3}~holds. The result is as follows.

\begin{theorem}\label{thm:1.5}
Let~$Z$~be a square~$(0,1)$-matrix with~$M(Z)=S$, where~$S$~is a finite set of positive integers. If, for every~$s\in S$~satisfying
\[
\operatorname{per}Z-s\in S
\quad\text{and}\quad
\operatorname{per}Z-s\ne s,
\]
the element~$s$~cannot be expressed as a sum of at least two elements of~$S$, where repetitions are allowed, then the terminal matrix~$\widetilde{Z}$~of every maximal sequence of contractions of~$Z$~satisfies $M(\widetilde{Z})=S$.
\end{theorem}

The rest of this paper is organized as follows. Section~\ref{sec:preliminaries} introduces the definitions and notation used in the subsequent sections and presents some basic lemmas. Section~\ref{sec:mainproofs} gives the proofs of Theorems~\ref{thm:1.2}--\ref{thm:1.5} in order. Section~\ref{sec:conclusion} concludes the paper and discusses some further problems.

\section{Preliminaries}\label{sec:preliminaries}
In this section, we first introduce the definitions and notation used in the subsequent sections.

Let~$Z=(z_{ij})$~be a nonnegative matrix, and let~$G(Z)$~be the bipartite graph whose two partite sets correspond to the rows and columns of~$Z$, respectively, in which a row vertex~$i$~is adjacent to a column vertex~$j$~if and only if~$z_{ij}>0$. Let~$N_Z(I)$~and~$N_Z(J)$~denote the set of column indices adjacent to the row index set~$I$~and the set of row indices adjacent to the column index set~$J$, respectively. In~$G(Z)$, a vertex of degree~$2$~is called a degree-two vertex, and a vertex of degree at least~$3$~is called a high-degree vertex. If two degree-two vertices are adjacent, they are said to form a degree-two pair. A degree-two vertex that has no degree-two neighbor is called an isolated degree-two vertex.

Let~$Z$~be a square matrix of order~$m\geqslant2$. If there exist positive integers~$r$~and~$s$~with~$r+s=m$~such that~$Z$~contains an~$r\times s$~zero submatrix, then~$Z$~is said to be partly decomposable. If~$Z$~is not partly decomposable, then it is said to be fully indecomposable.

A nonnegative square matrix is called doubly stochastic if each of its row sums and column sums is equal to~$1$.

We now present the required lemmas in order.

\begin{lemma}[{\cite{BrualdiShader1991}}]\label{lem:fi_minors}
Let~$Z$~be a~$(0,1)$-matrix of order~$m\geqslant2$. Then~$Z$~is fully indecomposable if and only if all its permanental minors are positive. Moreover, if~$Z$~is fully indecomposable, then each of its rows and columns contains at least two~ones.
\end{lemma}

\begin{lemma}[\cite{Schwarz1973}]\label{lem:strict_neighborhood}
Let~$Z$~be a fully indecomposable~$(0,1)$-matrix of order~$m\geqslant2$. Then for every nonempty proper subset~$I$~of the row index set, we have
\[
|N_Z(I)|\geqslant |I|+1.
\]
Similarly, for every nonempty proper subset~$J$~of the column index set, we have
\[
|N_Z(J)|\geqslant |J|+1.
\]
\end{lemma}

\begin{lemma}[\cite{BrualdiShader1991}]\label{lem:contraction}
Suppose that a square~$(0,1)$-matrix~$Z$~can be contracted to~$Z'$~in one contraction, and that~$(r,s)$~is the position at which the entry is changed from~$0$~to~$1$~during the contraction. Then
\[
\operatorname{per}Z=\operatorname{per}Z',
\]
and
\[
M(Z)=M(Z')\cup \{\operatorname{per}Z'-\operatorname{per}Z'(r,s)\}.
\]
In particular, $M(Z')\subseteq M(Z)$.
\end{lemma}

\begin{lemma}\label{lem:paired_neighbors}
Let~$Z$~be a noncontractible~$(0,1)$-matrix of order~$m\geqslant3$~all of whose permanental minors are positive. Suppose that a degree-two row vertex~$i$~and a degree-two column vertex~$j$~are adjacent in~$G(Z)$. Let~$v$~be the other neighbor of~$i$~and~$u$~be the other neighbor of~$j$, where~$v$~is a column vertex and~$u$~is a row vertex. Then~$z_{uv}=1$, and both~$u$~and~$v$~are high-degree vertices. Moreover, every degree-two vertex in~$G(Z)$~is either an isolated degree-two vertex or belongs to exactly one degree-two pair.
\end{lemma}

\begin{proof}
By Lemma~\ref{lem:fi_minors}, $Z$~is fully indecomposable. Since both~$i$~and~$j$~are degree-two vertices and~$z_{ij}=z_{iv}=z_{uj}=1$, if~$z_{uv}=0$, then~$Z$~is contractible by the~$1$~in position~$(i,j)$, which contradicts the noncontractibility of~$Z$. Hence~$z_{uv}=1$.

Since~$z_{uj}=z_{uv}=1$~and~$j\neq v$, the row vertex~$u$~has degree at least~$2$. Suppose that~$u$~has degree~$2$. Then~$N_Z(\{u\})=\{j,v\}$. Since~$N_Z(\{i\})=\{j,v\}$, we have
\[
N_Z(\{i,u\})=\{j,v\},\qquad
|N_Z(\{i,u\})|=2.
\]
Since~$\{i,u\}$~is a nonempty proper subset of the row index set, it follows from Lemma~\ref{lem:strict_neighborhood}~that
\[
|N_Z(\{i,u\})|\geqslant|\{i,u\}|+1=3,
\]
which contradicts~$|N_Z(\{i,u\})|=2$. Therefore, the degree of~$u$~is at least~$3$, that is, $u$~is a high-degree vertex.

We now prove that~$v$~is also a high-degree vertex. Since~$z_{iv}=z_{uv}=1$~and~$i\neq u$, the column vertex~$v$~has degree at least~$2$. Suppose that~$v$~has degree~$2$. Then~$N_Z(\{v\})=\{i,u\}$. Since~$N_Z(\{j\})=\{i,u\}$, we have
\[
N_Z(\{j,v\})=\{i,u\},\qquad
|N_Z(\{j,v\})|=2.
\]
Since~$\{j,v\}$~is a nonempty proper subset of the column index set, it follows from Lemma~\ref{lem:strict_neighborhood}~that
\[
|N_Z(\{j,v\})|
\geqslant|\{j,v\}|+1=3,
\]
which contradicts~$|N_Z(\{j,v\})|=2$. Therefore, the degree of~$v$~is at least~$3$, that is, $v$~is also a high-degree vertex.

Consequently, each of two adjacent degree-two vertices has exactly one high-degree neighbor. If a degree-two vertex has a degree-two neighbor, then it forms a unique degree-two pair with that neighbor; if both neighbors of a degree-two vertex are high-degree vertices, then it is called an isolated degree-two vertex.
\end{proof}

\begin{lemma}[{\cite{bapat}}]\label{lem:doubly_stochastic}
Let~$U$~be a doubly stochastic matrix of order~$m\geqslant2$. If
\[
\operatorname{per}U(i,j)\geqslant\operatorname{per}U
\qquad(i,j\in[m]),
\]
then~$U=J_m/m$, or~$U$~is equivalent under independent row and column permutations to
\[
\frac{1}{2}(I_m+P_m),
\]
where~$P_m$~is the permutation matrix corresponding to an~$m$-cycle.
\end{lemma}

\begin{lemma}\label{lem:integer_regular}
Let~$n\geqslant4$~and let~$C=(c_{ij})$~be a nonnegative integer matrix of order~$m$~whose row sums and column sums are all equal to~$n$. If
\[
\operatorname{per}C=n!,\qquad
\operatorname{per}C(i,j)\geqslant(n-1)!,
\quad i,j\in[m],
\]
then~$C=J_n$.
\end{lemma}

\begin{proof}
If~$m=1$, then~$C$~is a matrix of order~$1$. Since each row sum of~$C$~is equal to~$n$, we have~$C=(n)$, and hence~$\operatorname{per}C=n\neq n!$, which contradicts the assumption. Therefore, $m\geqslant2$.

Let
\[
U=\frac{1}{n}C.
\]
Since all row sums and column sums of~$C$~are equal to~$n$,
$U$~is a doubly stochastic matrix of order~$m$.
By the definition of the permanent, we have
\[
\operatorname{per}U
=\frac{\operatorname{per}C}{n^m}
=\frac{n!}{n^m}.
\]
On the other hand, for any~$i,j\in[m]$, we have
\[
\begin{aligned}
\operatorname{per}U(i,j)
&=\frac{\operatorname{per}C(i,j)}{n^{m-1}}
\geqslant\frac{(n-1)!}{n^{m-1}}
=\frac{n!}{n^m}
=\operatorname{per}U.
\end{aligned}
\]
Therefore, by Lemma~\ref{lem:doubly_stochastic}, after independent row and column permutations, we have
\[
U=\frac{1}{m}J_m
\qquad\text{or}\qquad
U=\frac{1}{2}(I_m+P_m),
\]
and hence
\[
C=\frac{n}{m}J_m
\qquad\text{or}\qquad
C=\frac{n}{2}(I_m+P_m).
\]
We consider the following two cases.

Case 1. Suppose that~$C=\frac{n}{m}J_m$. Since~$C$~is an integer matrix, $q=\frac{n}{m}$~is a positive integer, and hence
\[
\operatorname{per}C=q^m m!
=\prod_{i=1}^{m}(iq).
\]
If~$q\geqslant2$, then~$q,2q,\ldots,mq$~are precisely all the multiples of~$q$~among~$1,2,\ldots,n$. Since~$n=mq$, $n-1$~is not a multiple of~$q$. Moreover, since~$n-1>1$, the product defining~$n!$~contains not only all the above factors but also at least one additional factor~$n-1$~that is greater than~$1$. Therefore,
\[
n!>\prod_{i=1}^{m}(iq)=\operatorname{per}C,
\]
which contradicts~$\operatorname{per}C=n!$. Hence~$q=1$, that is, $m=n$, and consequently~$C=J_n$.

Case 2. Suppose that~$C=\frac{n}{2}(I_m+P_m)$. Since~$m\geqslant2$, the permutation matrix~$P_m$~has zero diagonal entries, and hence all diagonal entries of~$I_m+P_m$~are equal to~$1$. Since~$C$~is an integer matrix, $\frac{n}{2}$~must be an integer, that is, $n$~is even. Since the permutation corresponding to~$P_m$~is an~$m$-cycle, in the expansion of~$\operatorname{per}(I_m+P_m)$, if one row selects the entry corresponding to~$P_m$, then all the remaining rows along this cycle must also select the entries corresponding to~$P_m$. Therefore, the only nonzero terms are those obtained by selecting either all diagonal entries or all entries corresponding to~$P_m$, and each of these terms is equal to~$1$. Hence
\[
\operatorname{per}(I_m+P_m)=2.
\]
Consequently,
\[
\operatorname{per}C
=\left(\frac{n}{2}\right)^m
\operatorname{per}(I_m+P_m)
=2\left(\frac{n}{2}\right)^m.
\]
Since~$n$~is even and~$n\geqslant4$, we have~$n-1>1$, and~$n-1$~is relatively prime to both~$2$~and~$\frac{n}{2}$. Therefore, $n-1$~is relatively prime to~$2\left(\frac{n}{2}\right)^m$. However, $n-1\mid n!$, which contradicts
\[
\operatorname{per}C=2\left(\frac{n}{2}\right)^m=n!.
\]
Thus, this case is impossible.

Consequently, we must have~$C=J_n$.
\end{proof}

\begin{lemma}[{\cite{Belardo2011}}]
\label{lem:permanental_cycle_expansion}
Let~$Z=(z_{ab})$~be a square matrix of order~$m$, and let~$G$~be the corresponding weighted digraph, in which the weight of the arc~$a\to b$~is~$z_{ab}$. For any induced subgraph~$H$~of~$G$, let
\[
\Phi(H,x)=\operatorname{per}(xI-A(H)),
\]
where~$A(H)$~is the weighted adjacency matrix of~$H$, with the convention that~$\Phi(\varnothing,x)=1$. Fix a vertex~$v\in V(G)$. Then
\[
\begin{aligned}
\Phi(G,x)
={}&(x-z_{vv})\Phi(G-v,x)+\sum_{C\in\mathcal{C}_v(G)}
(-1)^{\ell(C)}\omega(C)
\Phi(G-V(C),x),
\end{aligned}
\]
where~$\mathcal{C}_v(G)$~is the set of directed cycles in~$G$~that contain~$v$~and have length at least~$2$, $\ell(C)$~denotes the length of the directed cycle~$C$, and
\[
\omega(C)=
\prod_{(a,b)\in E(C)}z_{ab}.
\]
\end{lemma}

The following corollary follows from the above lemma.

\begin{corollary}\label{cor:dag_permanental_minors}
Let~$D$~be a directed acyclic graph with vertex set~$[m]$, let~$A$~be its adjacency matrix, and let~$Z=I_m+A$. Let~$P_D(u,v)$~denote the number of directed paths from~$u$~to~$v$~in~$D$, with the convention that~$P_D(u,u)=1$, corresponding to the path of length zero. Then for any~$i,j\in[m]$, we have
\[
\operatorname{per}Z(i,j)=P_D(j,i).
\]
\end{corollary}

\begin{proof}
For any~$i,j\in[m]$, we introduce a new vertex~$v$~corresponding to the last row and the last column of the matrix. Construct the matrix
\[
B=
\begin{pmatrix}
Z&e_i\\
e_j^{\mathsf T}&0
\end{pmatrix},
\]
where~$e_i$~and~$e_j$~are the standard unit column vectors. Expanding the permanent first along the last row and then along the last column of the resulting matrix, we obtain
\[
\operatorname{per}B=\operatorname{per}Z(i,j).
\]

Let~$\widetilde B=-B$~and let~$G$~be the weighted digraph corresponding to~$\widetilde B$. By the construction of~$\widetilde B$, the only arcs incident with~$v$~are~$v\to j$~and~$i\to v$, and the diagonal entry corresponding to~$v$~is~$0$. All other arcs in~$G$~corresponding to off-diagonal entries come from the directed acyclic graph~$D$, and all arcs have weight~$-1$. Therefore, for any directed cycle in~$G$~containing~$v$, deleting the vertex~$v$~and the two arcs~$i\to v$~and~$v\to j$~yields a directed path from~$j$~to~$i$~in~$D$. Conversely, for any directed path from~$j$~to~$i$~in~$D$, adding the vertex~$v$~and the above two arcs yields a directed cycle in~$G$~containing~$v$. Hence the directed cycles in~$G$~containing~$v$~are in one-to-one correspondence with the directed paths from~$j$~to~$i$~in~$D$. When~$i=j$, the path of length zero corresponds to the directed cycle~$v\to i\to v$.

By Lemma~\ref{lem:permanental_cycle_expansion}, setting~$x=0$, we obtain
\[
\Phi(G,0)
=
\sum_{C\in\mathcal C_v(G)}
(-1)^{\ell(C)}\omega(C)
\Phi(G-V(C),0).
\]
Since each directed cycle~$C$~containing~$v$~consists of~$\ell(C)$~arcs, each of which has weight~$-1$, we have~$\omega(C)=(-1)^{\ell(C)}$. Hence
\[
(-1)^{\ell(C)}\omega(C)=(-1)^{2\ell(C)}=1.
\]

On the other hand, since~$v\in V(C)$, $\Phi(G-V(C),0)$~is precisely the permanent of a principal submatrix of~$Z$. Since each product term in the expansion of the permanent contains exactly one entry from each row and each column, if a nonzero term contains an off-diagonal entry, then following the arcs corresponding to the selected off-diagonal entries necessarily gives a directed cycle, which contradicts the fact that~$D$~is a directed acyclic graph. Therefore, all terms other than the product of the main diagonal entries are zero. Since all the main diagonal entries of this principal submatrix are equal to~$1$, its permanent is equal to~$1$. Thus, the term corresponding to each directed cycle containing~$v$~in the expansion is equal to~$1$. Since these directed cycles are in one-to-one correspondence with the directed paths from~$j$~to~$i$~in~$D$, we obtain
\[
\Phi(G,0)
=\sum_{C\in\mathcal C_v(G)}1
=|\mathcal C_v(G)|
=P_D(j,i).
\]
By the definition of~$\Phi(G,x)$~and the fact that~$\widetilde B=-B$, we have
\[
\Phi(G,0)
=\operatorname{per}(-\widetilde B)
=\operatorname{per}B
=\operatorname{per}Z(i,j).
\]
That is,
\[
\operatorname{per}Z(i,j)=P_D(j,i).
\]
This completes the proof.
\end{proof}

\section{Proofs of the main theorems}\label{sec:mainproofs}
\noindent\textbf{Proof of Theorem~\ref{thm:1.2}.}
Consider an arbitrary maximal contraction sequence of~$Z$, and let~$Z_0$~be its terminal matrix of order~$h$. Since each contraction reduces the order of the matrix by~$1$, the sequence is finite, and~$Z_0$~is noncontractible.

By Lemma~\ref{lem:contraction}, we have~$\operatorname{per}Z_0=\operatorname{per}Z=n!$~and~$M(Z_0)\subseteq\{(n-1)!,(n-1)(n-1)!\}$. Since~$Z_0$~is a~$(0,1)$-matrix of order~$h$, we have~$\operatorname{per}Z_0=n!\leqslant h!$, and hence~$h\geqslant n\geqslant4$.

Consider any row of~$Z_0$. Suppose that there are~$a$~nonzero entries whose corresponding permanental minors are equal to~$(n-1)!$~and~$b$~nonzero entries whose corresponding permanental minors are equal to~$(n-1)(n-1)!$. Expanding the permanent along this row, we obtain~$n!=a(n-1)!+b(n-1)(n-1)!$, that is, $a+(n-1)b=n$.
Since~$a$~and~$b$~are nonnegative integers, if~$b\geqslant2$, then it follows from~$n\geqslant4$~that
\[
(n-1)b\geqslant2(n-1)>n,
\]
which contradicts~$a+(n-1)b=n$. Therefore, $b=0$~or~$b=1$. If~$b=0$, then~$a=n$; if~$b=1$, then~$a=1$. Hence, each row and each column of~$Z_0$~contains either exactly two or exactly~$n$~ones.

In each degree-two row and each degree-two column, exactly one nonzero entry has a corresponding permanental minor equal to $(n-1)(n-1)!$. Since every nonzero entry in a row or column of degree $n$ has a corresponding permanental minor equal to $(n-1)!$, the unique nonzero entry in each degree-two row whose corresponding permanental minor equals $(n-1)(n-1)!$ must lie in a degree-two column. Similarly, the unique nonzero entry in each degree-two column whose corresponding permanental minor equals this value must lie in a degree-two row. By Lemma~\ref{lem:paired_neighbors}, each degree-two vertex has at most one degree-two neighbor. Moreover, if two degree-two vertices form a degree-two pair, then the two external neighbors of this pair are both high-degree vertices and are adjacent to each other. Therefore, these positions establish a one-to-one correspondence between the degree-two rows and the degree-two columns, and hence all degree-two vertices are paired. Let $\lambda$ denote the number of degree-two pairs. Since each degree-two pair contains exactly one degree-two row vertex and one degree-two column vertex, the numbers of degree-two row vertices and degree-two column vertices are both equal to $\lambda$. Since $Z_0$ is a square matrix, the numbers of high-degree row vertices and high-degree column vertices are also equal. Denote this common number by $t$.

If~$\lambda=0$, then each row and each column of~$Z_0$~contains exactly~$n$~ones. Since~$\operatorname{per}Z_0=n!$~and
\[
\operatorname{per}Z_0(i,j)\geqslant(n-1)!
\]
for any~$i,j\in[h]$, it follows from Lemma~\ref{lem:integer_regular}~that~$Z_0=J_n$.

We now consider the case where~$\lambda\geqslant1$. Since there is at least one degree-two pair, Lemma~\ref{lem:paired_neighbors}~implies that the two external neighbors of this pair are both high-degree vertices. Therefore, the row part and the column part each contain at least one high-degree vertex, so~$t\geqslant1$. After suitable independent row and column permutations, $Z_0$~can be written as
\[
Z_0=
\begin{pmatrix}
B&X\\
Y&I_\lambda
\end{pmatrix}.
\]
Here, $B$~is a~$(0,1)$-matrix of order~$t$~representing the adjacency relations between high-degree row vertices and high-degree column vertices; $X$~is a~$t\times\lambda$~$(0,1)$-matrix representing the adjacency relations between high-degree row vertices and degree-two column vertices; $Y$~is a~$\lambda\times t$~$(0,1)$-matrix representing the adjacency relations between degree-two row vertices and high-degree column vertices; and~$I_\lambda$~represents the adjacency relations between degree-two row vertices and degree-two column vertices. Since each degree-two pair contains exactly one edge joining its two vertices, the lower right block is the identity matrix~$I_\lambda$~of order~$\lambda$. Since each degree-two column vertex is adjacent to exactly one high-degree row vertex in addition to the degree-two row vertex with which it is paired, each column of~$X$~contains exactly one~$1$. Similarly, each row of~$Y$~also contains exactly one~$1$.

For the~$a$th degree-two pair, let~$r(a)$~and~$s(a)$~denote the indices of its adjacent high-degree row and column vertices, respectively, where~$a\in[\lambda]$~and~$r(a),s(a)\in[t]$. Thus,
\[
x_{r(a),a}=1,\qquad y_{a,s(a)}=1, \qquad b_{r(a),s(a)}=1.
\]

Let~$C=B+XY$. Then~$C$~is a nonnegative integer matrix of order~$t$.

We now prove that each row sum and each column sum of~$C$~is equal to~$n$.
Let~$\mathbf{1}_t$~and~$\mathbf{1}_\lambda$~denote the all-ones column vectors of lengths~$t$~and~$\lambda$, respectively. Since each row of~$Y$~contains exactly one~$1$~and each column of~$X$~contains exactly one~$1$, we have
\[
Y\mathbf{1}_t=\mathbf{1}_\lambda,
\qquad
\mathbf{1}_t^{\mathsf T}X
=\mathbf{1}_\lambda^{\mathsf T}.
\]
On the other hand, each high-degree row of~$Z_0$~has degree~$n$~and consists of the corresponding rows of~$B$~and~$X$. Therefore,
\[
B\mathbf{1}_t+X\mathbf{1}_\lambda
=n\mathbf{1}_t.
\]
It follows that
\[
\begin{aligned}
C\mathbf{1}_t
=(B+XY)\mathbf{1}_t
=B\mathbf{1}_t+X(Y\mathbf{1}_t)
=B\mathbf{1}_t+X\mathbf{1}_\lambda
=n\mathbf{1}_t.
\end{aligned}
\]
Hence each row sum of~$C$~is equal to~$n$.

Similarly, each high-degree column of~$Z_0$~has degree~$n$~and consists of the corresponding columns of~$B$~and~$Y$. Therefore,
\[
\mathbf{1}_t^{\mathsf T}B
+\mathbf{1}_\lambda^{\mathsf T}Y
=n\mathbf{1}_t^{\mathsf T}.
\]
It follows that
\[
\begin{aligned}
\mathbf{1}_t^{\mathsf T}C
=\mathbf{1}_t^{\mathsf T}(B+XY)
=\mathbf{1}_t^{\mathsf T}B
  +(\mathbf{1}_t^{\mathsf T}X)Y
=\mathbf{1}_t^{\mathsf T}B
  +\mathbf{1}_\lambda^{\mathsf T}Y
=n\mathbf{1}_t^{\mathsf T},
\end{aligned}
\]
and hence each column sum of~$C$~is also equal to~$n$.

Since~$Z_0$~is a~$(0,1)$-matrix, its permanent is equal to the number of perfect matchings in the corresponding bipartite graph. Consider any degree-two pair, and let~$i_a$~and~$j_a$~be its degree-two row and column vertices, respectively, and let~$r(a)$~and~$s(a)$~be its adjacent high-degree row and column vertices, respectively. In any perfect matching, either the internal edge~$i_aj_a$~of the degree-two pair is selected, or the two external edges~$r(a)j_a$~and~$i_as(a)$~are selected simultaneously. When both external edges are selected, they can be replaced by a single edge joining the high-degree row vertex~$r(a)$~and the high-degree column vertex~$s(a)$.

We now regard~$C=B+XY$~as the adjacency matrix of a bipartite multigraph whose two partite sets correspond to the high-degree rows and columns of~$Z_0$, respectively. For any~$u,v\in[t]$, the entry
\[
c_{uv}=b_{uv}+(XY)_{uv}
\]
represents the number of edges between the high-degree row vertex~$u$~and the high-degree column vertex~$v$. Here, $b_{uv}$~represents the number of direct edges between these two vertices, while~$(XY)_{uv}$~represents the number of degree-two pairs satisfying~$r(a)=u$~and~$s(a)=v$. Each such degree-two pair corresponds to an edge joining~$u$~and~$v$, and the edges arising from distinct degree-two pairs are counted as distinct edges.

For any perfect matching in~$G(Z_0)$, if it contains direct edges between high-degree row vertices and high-degree column vertices, then these edges are also selected in the corresponding perfect matching of the bipartite multigraph. For each degree-two pair, if the perfect matching contains its internal edge, then the edge arising from this degree-two pair is not selected in the corresponding perfect matching of the bipartite multigraph; if the perfect matching contains its two external edges, then the edge arising from this degree-two pair is selected in the corresponding perfect matching of the bipartite multigraph. Therefore, each perfect matching in~$G(Z_0)$~corresponds to a unique perfect matching in the bipartite multigraph. Conversely, given any perfect matching in the bipartite multigraph, we can uniquely determine a perfect matching in~$G(Z_0)$. Hence, by the definition of the permanent, we obtain
\[
\operatorname{per}C
=\operatorname{per}Z_0
=n!.
\]

Furthermore, choose an arbitrary high-degree row and an arbitrary high-degree column, denoted by~$u$~and~$v$, respectively, and delete the corresponding row and column from~$Z_0$. For any degree-two pair~$a$, if its adjacent high-degree row vertex or high-degree column vertex is deleted, then its two external edges cannot be selected simultaneously. Hence, the internal edge~$i_aj_a$~of this degree-two pair must be selected in every perfect matching of the remaining bipartite graph. If neither of its adjacent high-degree vertices is deleted, then there are still two possible ways to match the vertices of this degree-two pair, namely, selecting the internal edge~$i_aj_a$~or simultaneously selecting the two external edges~$r(a)j_a$~and~$i_as(a)$. Therefore, after deleting the high-degree row~$u$~and the high-degree column~$v$, the perfect matchings in the two resulting bipartite graphs are still in one-to-one correspondence, and hence
\[
\operatorname{per}C(u,v)
=\operatorname{per}Z_0(u,v).
\]
Since
\[
\operatorname{per}Z_0(u,v)\in M(Z_0)
\subseteq\{(n-1)!,(n-1)(n-1)!\},
\]
we have
\[
\operatorname{per}C(u,v)
=\operatorname{per}Z_0(u,v)
\geqslant(n-1)!.
\]

Combining the above results, we see that~$C$~is a nonnegative integer matrix of order~$t$~whose row sums and column sums are all equal to~$n$ and which satisfies
\[
\operatorname{per}C=n!,
\qquad
\operatorname{per}C(u,v)\geqslant(n-1)!
\quad (u,v\in[t]).
\]
Therefore, by Lemma~\ref{lem:integer_regular}, we have~$C=J_n$. Since~$C$~is a matrix of order~$t$, it follows that~$t=n$. Since~$\lambda\geqslant1$, consider an arbitrary degree-two pair~$a$. By the properties of~$B$, $X$~and~$Y$~established above, we have
\[
c_{r(a),s(a)}
=b_{r(a),s(a)}+(XY)_{r(a),s(a)}
\geqslant1+x_{r(a),a}y_{a,s(a)}
=2,
\]
which contradicts~$C=J_n$. Therefore, the case~$\lambda\geqslant1$~cannot occur. Combining the above two cases, we conclude that~$\lambda=0$~and~$Z_0=J_n$. Hence every maximal contraction sequence of~$Z$~terminates at~$J_n$.

Since~$Z$~is of order~$m$~and the terminal matrix~$J_n$~is of order~$n$, and each contraction reduces the order of the matrix by~$1$, every maximal contraction sequence has length~$m-n$.

Finally, suppose that
\[
M(Z)=\{(n-1)!,(n-1)(n-1)!\}.
\]
Since~$\operatorname{per}Z=n!$~and the permanent of a~$(0,1)$-matrix of order~$m$~is at most~$m!$, we have~$n!\leqslant m!$, and hence~$m\geqslant n$.

We now prove that~$m\neq n$. Since we have already proved that every maximal sequence of contractions terminates at~$J_n$~and has length~$m-n$, it follows that if~$m=n$, then the length of every maximal sequence of contractions is~$0$. Hence, the initial matrix coincides with the terminal matrix, that is, $Z=J_n$. Therefore,
\[
M(Z)=\{(n-1)!\},
\]
which contradicts the fact that~$M(Z)$~contains two distinct values. Thus, $m>n$. This completes the proof.

\hfill$\square$

\par\addvspace{\baselineskip}
\noindent\textbf{Proof of Theorem~\ref{thm:1.3}.}
Since a matrix of order~$m$~has~$m^2$~positions, each of which corresponds to at most one permanental minor value, the upper bound~$h(m)\le m^2$~is obvious.

We now prove the lower bound. Choose integers~$k\ge 1$~and~$\tau\ge 0$~such that~$m=k+\tau+2$.
Arrange the vertices in the order~$u_1,\ldots,u_k,c,d,v_1,\ldots,v_\tau$,
and construct a digraph~$D$~whose arc set consists of the following types of arcs:
\begin{align*}
&u_i\to u_j
&& (1\le i<j\le k),\\
&u_i\to c,\quad u_i\to d
&& (1\le i\le k),\\
&c\to d,\\
&c\to v_1
&& (\tau\ge 1),\\
&d\to v_t
&& (1\le t\le\tau),\\
&v_{t-1}\to v_t
&& (2\le t\le\tau).
\end{align*}
There are no other arcs in~$D$. Since each arc is directed from an earlier vertex to a later vertex in the above ordering, $D$~is a directed acyclic graph.

Let~$A$~be the adjacency matrix of~$D$~and let~$Z=I_m+A$. By Corollary~\ref{cor:dag_permanental_minors}, for any vertices~$x,y$, we have~$\operatorname{per}Z(x,y)=P_D(y,x)$. Therefore, to obtain the corresponding permanental minor values, it suffices to count the directed paths between certain vertices in~$D$.

Fix any~$i\in[k]$. A directed path from~$u_i$~to~$c$~may pass through any subset of~$\{u_{i+1},\ldots,u_k\}$~in increasing order of indices before reaching~$c$. Since each such subset uniquely determines a directed path, we have~$P_D(u_i,c)=2^{k-i}$. The directed paths from~$u_i$~to~$d$~can be divided into two classes. If a path does not pass through~$c$, it is also uniquely determined by a subset of~$\{u_{i+1},\ldots,u_k\}$, and hence there are~$2^{k-i}$~such paths. If a path passes through~$c$, it is obtained by appending the arc~$c\to d$~to a directed path from~$u_i$~to~$c$, and hence there are also~$2^{k-i}$~such paths. Therefore,
\[
P_D(u_i,d)=2^{k-i}+2^{k-i}=2^{k-i+1}.
\]
Let~$v_0=c$. Then~$P_D(u_i,v_0)=P_D(u_i,c)=2^{k-i}$.

If~$\tau\geqslant1$, then since the in-neighbors of~$v_1$~are precisely~$c$~and~$d$, we have
\[
P_D(u_i,v_1)
=P_D(u_i,c)+P_D(u_i,d)
=2^{k-i}+2^{k-i+1}
=3\cdot2^{k-i}.
\]

If~$2\leqslant t\leqslant\tau$, since the in-neighbors of~$v_t$~are precisely~$d$~and~$v_{t-1}$, by repeatedly applying the recurrence relation for the number of paths, we obtain
\begin{align*}
P_D(u_i,v_t)
&=P_D(u_i,d)+P_D(u_i,v_{t-1})\\
&=2^{k-i+1}+P_D(u_i,d)+P_D(u_i,v_{t-2})\\
&=2\cdot2^{k-i+1}+P_D(u_i,v_{t-2})\\
&=\cdots\\
&=(t-1)2^{k-i+1}+P_D(u_i,v_1)\\
&=(t-1)2^{k-i+1}+P_D(u_i,c)+P_D(u_i,d)\\
&=(t-1)2^{k-i+1}+2^{k-i}+2^{k-i+1}\\
&=(2t+1)2^{k-i}.
\end{align*}
Combining the above results, for any~$i\in[k]$~and~$0\leqslant t\leqslant\tau$, we have
\[
P_D(u_i,v_t)=(2t+1)2^{k-i}.
\]
By Corollary~\ref{cor:dag_permanental_minors}, we have
\[
\operatorname{per}Z(v_t,u_i)
=P_D(u_i,v_t)
=(2t+1)2^{k-i}.
\]
Let~$a=k-i$. Then
\begin{equation}
\{2^a(2t+1):0\leqslant a\leqslant k-1,\ 0\leqslant t\leqslant\tau\}
\subseteq M(Z).
\label{eq:distinct_minor_values}
\end{equation}
Since every positive integer can be uniquely expressed as the product of a nonnegative integer power of~$2$~and a positive odd integer, the numbers~$2^a(2t+1)$~corresponding to distinct pairs of indices~$(a,t)$~are pairwise distinct. Therefore, the set on the left-hand side of~\eqref{eq:distinct_minor_values}~contains exactly~$k(\tau+1)$~distinct positive integers.

Moreover, by taking~$i=1$~in~$P_D(u_i,d)=2^{k-i+1}$, we obtain
\[
\operatorname{per}Z(d,u_1)=P_D(u_1,d)=2^k.
\]
Since~$0\leqslant a\leqslant k-1$~and~$2t+1$~is odd, $2^k$~is distinct from all the numbers on the left-hand side of~\eqref{eq:distinct_minor_values}. Since each arc in~$D$~is directed from an earlier vertex to a later vertex in the above ordering and~$c$~appears after~$u_1$, there is no directed path from~$c$~to~$u_1$, and hence
\[
\operatorname{per}Z(u_1,c)=P_D(c,u_1)=0.
\]
Since all the numbers on the left-hand side of~\eqref{eq:distinct_minor_values}~are positive integers, $0$~is distinct from all these numbers. Combining the above results, we conclude that~$M(Z)$~contains at least~$k(\tau+1)+2$~distinct values. By the definition of~$h(m)$, we have
\[
h(m)\geqslant |M(Z)|\geqslant k(\tau+1)+2.
\]

Finally, for a given integer~$m\geqslant3$, we have~$k+\tau+2=m$, that is, $k+(\tau+1)=m-1$. By the arithmetic-geometric mean inequality, we have
\[
k(\tau+1)
\leqslant \left(\frac{k+\tau+1}{2}\right)^2
=\frac{(m-1)^2}{4}.
\]
The above product attains its maximum when~$k$~and~$\tau+1$~are as close as possible. Therefore, we take
\[
k=\left\lfloor\frac{m-1}{2}\right\rfloor,
\qquad
\tau+1=\left\lceil\frac{m-1}{2}\right\rceil.
\]
In this case,
\[
k(\tau+1)
=\left\lfloor\frac{m-1}{2}\right\rfloor
 \left\lceil\frac{m-1}{2}\right\rceil
=\left\lfloor\frac{(m-1)^2}{4}\right\rfloor.
\]
It follows that
\[
h(m)\geqslant \left\lfloor\frac{(m-1)^2}{4}\right\rfloor+2.
\]
Therefore,
\[
\left\lfloor\frac{(m-1)^2}{4}\right\rfloor+2
\leqslant h(m)\leqslant m^2,
\qquad m\geqslant3.
\]
On the other hand, Brualdi and Shader~\cite{BrualdiShader1991}~have proved that
~$h(m)\geqslant 2m-3$.
Combining this with the bounds established above, we obtain
\[
\max\left\{
2m-3,\,
\left\lfloor\frac{(m-1)^2}{4}\right\rfloor+2
\right\}
\leqslant h(m)\leqslant m^2.
\]
Since~$m-1\geqslant\frac{m}{2}$~for~$m\geqslant3$~and~$x\leqslant\lfloor x\rfloor+1$~for every real number~$x$, we have
\[
\frac{m^2}{16}
\leqslant \frac{(m-1)^2}{4}
\leqslant \left\lfloor\frac{(m-1)^2}{4}\right\rfloor+2
\leqslant h(m)\leqslant m^2.
\]
Consequently, $h(m)$~has quadratic order of growth, that is, $h(m)=\Theta(m^2)$.

This completes the proof of the theorem.
\hfill$\square$

\par\addvspace{\baselineskip}
\noindent\textbf{Proof of Theorem~\ref{thm:1.5}.}
If~$Z$~is noncontractible, then the terminal matrix of any maximal sequence of contractions of~$Z$~is~$Z$~itself, so the conclusion holds. Now suppose that~$Z$~is contractible. Let~$Z'=(z'_{ij})$~be the matrix obtained from~$Z$~by an arbitrary contraction, and let~$(r,k)$~denote the position in~$Z'$~corresponding to the entry changed from~$0$~to~$1$~during the contraction. By Lemma~\ref{lem:contraction}, we have
\[
\operatorname{per}Z'=\operatorname{per}Z,\qquad
M(Z)=M(Z')\cup
\{\operatorname{per}Z'-\operatorname{per}Z'(r,k)\}.
\]
Since~$M(Z)=S$, it follows that
\[
\operatorname{per}Z'-\operatorname{per}Z'(r,k)\in S,
\qquad M(Z')\subseteq S.
\]

If~$\operatorname{per}Z'-\operatorname{per}Z'(r,k)\in M(Z')$,
then~$M(Z')=M(Z)=S$.

Now suppose that~$\operatorname{per}Z'-\operatorname{per}Z'(r,k)\notin M(Z')$. Set
\[
s=\operatorname{per}Z'-\operatorname{per}Z'(r,k).
\]
Then~$s\in S\setminus M(Z')$. Since~$\operatorname{per}Z'=\operatorname{per}Z$, we have
\[
\begin{aligned}
\operatorname{per}Z-s
=\operatorname{per}Z-
\bigl(\operatorname{per}Z'-\operatorname{per}Z'(r,k)\bigr)
=\operatorname{per}Z'(r,k)\in M(Z')\subseteq S.
\end{aligned}
\]
Since~$s\notin M(Z')$, whereas~$\operatorname{per}Z-s\in M(Z')$, we have~$\operatorname{per}Z-s\ne s$. Therefore,~$s$~satisfies the conditions of the theorem and cannot be expressed as a sum of at least two elements of~$S$.

On the other hand, since~$z'_{rk}=1$, expanding the permanent of~$Z'$~along its~$r$th row, we obtain
\[
\operatorname{per}Z'
=\operatorname{per}Z'(r,k)
+\sum_{\substack{j\ne k\\z'_{rj}=1}}
\operatorname{per}Z'(r,j).
\]
It follows that
\[
\begin{aligned}
s
=\operatorname{per}Z'(r,k)
+\sum_{\substack{j\ne k\\z'_{rj}=1}}
\operatorname{per}Z'(r,j)
-\operatorname{per}Z'(r,k)
=\sum_{\substack{j\ne k\\z'_{rj}=1}}
\operatorname{per}Z'(r,j).
\end{aligned}
\]
Since~$s>0$, the right-hand side contains at least one term. If the right-hand side contains exactly one term, then~$s$~is the value of a permanental minor of~$Z'$, contradicting~$s\notin M(Z')$. Therefore, the right-hand side contains at least two terms. Since each term belongs to~$M(Z')\subseteq S$, this expresses~$s$~as a sum of at least two elements of~$S$, a contradiction. Thus, we must have
\[
\operatorname{per}Z'-\operatorname{per}Z'(r,k)\in M(Z'),
\]
and hence
\[
M(Z')=M(Z)=S.
\]

Since the contraction position is arbitrary, every single contraction preserves the set of permanental-minor values. Repeatedly applying the above conclusion, we obtain that the terminal matrix~$\widetilde{Z}$~of every maximal sequence of contractions of~$Z$~satisfies
\[
M(\widetilde{Z})=S.
\]

This completes the proof.
\hfill$\square$

\section{Further discussion}\label{sec:conclusion}
First, we determine the terminal matrix and the length of every maximal contraction sequence of a matrix satisfying the prescribed conditions on its permanent and the values of its permanental minors, thereby solving Problem 1. Second, we prove that $h(m)$ has quadratic order of growth in $m$, thereby answering Problem 2. Finally, we construct a $6\times 6$ $(0,1)$-matrix $Z$ satisfying $M(Z)=\{1,2,3,4,7\}$ and prove that there is no noncontractible $(0,1)$-matrix having the same set of permanental minors as $Z$, thereby giving a negative answer to Problem~\ref{prob3}. In addition, we give a sufficient condition under which the conclusion of Problem~\ref{prob3} holds. However, for a general finite set $S$ of positive integers, the question of when there exists a noncontractible $(0,1)$-matrix $B$ satisfying $M(B)=S$ remains open.

\section*{Declaration of competing interest}
The authors declare that they have no competing interests.

\section*{Data availability}
The Maple program used to verify the counterexample is given in Appendix~A. The enumeration results are reported in Table~A.1.

\renewcommand\refname{References}

\appendix

\renewcommand{\thesection}{Appendix~\Alph{section}}

\section{Discussion of a Counterexample to Problem~3}
\label{app:problem3}

\renewcommand{\thetable}{\Alph{section}.\arabic{table}}
\setcounter{table}{0}

This appendix gives a detailed discussion of the counterexample constructed from the $6\times 6$ $(0,1)$-matrix given in Section~1.

Let
\[
Z=
\begin{pmatrix}
1&1&0&0&0&0\\
1&1&1&0&0&0\\
0&0&1&1&0&0\\
0&1&0&1&1&1\\
0&0&1&1&1&0\\
1&0&0&0&0&1
\end{pmatrix}.
\]
First, by directly computing all permanental minors of~$Z$, we obtain
\[
\left(\operatorname{per}Z(i,j)\right)_{1\leqslant i,j\leqslant 6}
=
\begin{pmatrix}
4&4&2&2&4&4\\
3&3&2&2&4&3\\
2&2&4&4&4&2\\
1&1&2&2&4&1\\
1&1&2&2&4&1\\
1&1&2&2&4&7
\end{pmatrix}.
\]
Therefore,
\[
S=M(Z)=\{1,2,3,4,7\}.
\]

Suppose, to the contrary, that there exists a noncontractible~$(0,1)$-matrix~$B$~of order~$m$~such that~$M(B)=S$.

If $m=1$, then $M(B)=\{1\}$, so $m\geqslant 2$. Since $M(B)=S$ and $0\notin S$, all permanental minors of $B$ are positive. By Lemma~\ref{lem:fi_minors}, $B$ is fully indecomposable, and every row and every column contains at least two ones. Since $1\in M(B)$, there exists an $(m-1)\times(m-1)$ submatrix $T$ such that $\operatorname{per}T=1$. Brualdi and Shader~[6] showed that a square $(0,1)$-matrix has permanent equal to $1$ if and only if, after suitable row and column permutations, it can be transformed into a triangular matrix with all diagonal entries equal to $1$. Thus, since $\operatorname{per}T=1$, we may apply suitable row and column permutations to $T$ so that it becomes an upper triangular matrix with all diagonal entries equal to $1$. Meanwhile, we apply the corresponding row and column permutations to~$B$, placing the deleted row first and the deleted column last, and reordering the remaining rows and columns so that~$T$~becomes an upper triangular matrix with all diagonal entries equal to~$1$. Thus, $B$ can be written as
\[
B=[C\mid w],
\]
where $C$ is an $m\times(m-1)$ $(0,1)$-matrix, $w$ is a $(0,1)$-column vector, and the matrix obtained by deleting the first row of $C$ is exactly $T$.

Since $T$ is an upper triangular matrix with all diagonal entries equal to $1$, all entries below the first entry in its first column are zero. Since $T$ is obtained from $C$ by deleting the first row, the entry in the second row of the first column of $B$ is $1$, while all entries from the third row to the $m$th row of this column are $0$. Since every column of $B$ contains at least two ones, the first column of $B$ must also contain a $1$ in its first row. Thus, this column contains exactly two ones. Expanding the permanent of $B$ along its first column, we obtain
\[
\operatorname{per}B
=\operatorname{per}B(1,1)+\operatorname{per}B(2,1).
\]

Since $\operatorname{per}B(1,1),\operatorname{per}B(2,1)\in S$, it follows that $\operatorname{per}B\in S+S$, where
\begin{equation}
\begin{aligned}
S+S
=\{s_1+s_2:s_1,s_2\in S\}
=\{2,3,4,5,6,7,8,9,10,11,14\}.
\end{aligned}
\tag{A.1}
\label{eq:app_sumset}
\end{equation}

To explain how the matrix~$B$~is obtained from a~$1\times 1$~matrix by successive expansions, we first describe how to reduce the order of a matrix by one. Since the entries in the last column of the resulting matrix may be greater than~$1$, we allow these entries to be nonnegative integers during the reduction process.

Let $R'$ be a matrix of order $n+1$ whose first $n$ columns have entries equal to $0$ or $1$, and whose last column has nonnegative integer entries. Suppose that the matrix obtained by deleting the first row and the last column of $R'$ is an upper triangular matrix with all diagonal entries equal to $1$. The last row of this upper triangular matrix is $(0,\ldots,0,1)$; therefore, the entries in the last row of $R'$ in its first $n$ columns are $0,\ldots,0,1$, respectively. Thus, $R'$ can be written as
\[
R'=
\begin{pmatrix}
C&u&v\\
0&1&b
\end{pmatrix},
\]
where $C$ is an $n\times(n-1)$ $(0,1)$-matrix, $u\in\{0,1\}^{n}$, $v\in\mathbb Z_{\geqslant0}^{n}$, and $b\in\mathbb Z_{\geqslant0}$. We adopt the convention that $C$ is an empty matrix when $n=1$.
Expanding the permanent of $R'$ along its last row, we obtain
\[
\operatorname{per}R'
=\operatorname{per}[C\mid v]+b\operatorname{per}[C\mid u]
=\operatorname{per}[C\mid v+bu].
\]
By combining the last two columns $u$ and $v$ of the matrix obtained by deleting the last row of $R'$ into one column $v+bu$, we obtain a matrix $[C\mid v+bu]$ of order $n$, which has the same permanent as $R'$. Its first $n-1$ columns are still $(0,1)$-columns, and its last column $v+bu$ has nonnegative integer entries. When $n\geqslant2$, the matrix obtained by deleting the first row of $C$ is exactly the matrix obtained from $R'(1,n+1)$ by deleting its last row and last column. Hence, it is still an upper triangular matrix with all diagonal entries equal to $1$. Therefore, we can continue reducing the order until we obtain a matrix of order one.

Conversely, let $R=[C\mid w]$ be an $n\times n$ matrix. If we expand $R$ to obtain $R'$, then reducing $R'$ should give exactly $R$. Since reducing $R'$ gives $[C\mid v+bu]$, and the first $n-1$ columns of this matrix are the same as those of $R$, the two matrices are equal if and only if their last columns are equal, that is,
\[
v+bu=w.
\]
Therefore, for a given $w$, choose any $u$ and $b$ satisfying $u\in\{0,1\}^{n}$, $b\in\mathbb Z_{\geqslant0}$, and $w-bu\geqslant0$, and set $v=w-bu$. This gives one expansion step:
\begin{equation}
[C\mid w]\longmapsto
\begin{pmatrix}
C&u&w-bu\\
0&1&b
\end{pmatrix}.
\tag{A.2}
\label{eq:app_expansion}
\end{equation}
Here, $w-bu\geqslant0$ means that every component of $w-bu$ is a nonnegative integer.

By successively reducing the order of the matrix $B$, we eventually obtain a matrix of order one. Since each reduction preserves the permanent, the resulting matrix is $(\operatorname{per}B)$. Reversing these reductions, we can obtain $B$ from $(\operatorname{per}B)$ by successively applying the expansion in~\eqref{eq:app_expansion}.

For the expansion in~\eqref{eq:app_expansion}, we consider two cases. First, we delete row $i$ and column $j$ from $R$, where $i\in[n]$ and $j\in[n-1]$. After deleting the corresponding row and column from $R'$, we expand its permanent along the last row. Since the entries in the last row corresponding to the two newly added columns are $1$ and $b$, respectively, we have
\[
\begin{aligned}
\operatorname{per}R'(i,j)
=\operatorname{per}[C_{(i,j)}\mid v_{(i)}]
+b\operatorname{per}[C_{(i,j)}\mid u_{(i)}]
=\operatorname{per}[C_{(i,j)}\mid v_{(i)}+bu_{(i)}],
\end{aligned}
\]
where $C_{(i,j)}$ denotes the matrix obtained from $C$ by deleting row $i$ and column $j$, and $u_{(i)}$ and $v_{(i)}$ denote the column vectors obtained by deleting the $i$th components of $u$ and $v$, respectively.
Since~$v+bu=w$, we have~$v_{(i)}+bu_{(i)}=w_{(i)}$. Noting that~$R(i,j)=[C_{(i,j)}\mid w_{(i)}]$, we obtain
\[
\operatorname{per}R'(i,j)=\operatorname{per}R(i,j).
\]

Second, we delete row $i$ and the last column from $R$. After deleting the corresponding row $i$ and the last column from $R'$, the last row of the resulting matrix contains exactly one nonzero entry, namely $1$. Expanding the permanent along this row, the remaining matrix is exactly the matrix obtained by deleting row $i$ from $C$. Denote this matrix by $C_{(i)}$; then $R(i,n)=C_{(i)}$. Therefore,
\[
\operatorname{per}\bigl(R'(i,n+1)\bigr)
=
\operatorname{per}\bigl(R(i,n)\bigr).
\]

In summary, every permanental-minor value of $R$ also occurs among the permanental minors of $R'$, that is,
\[
M(R)\subseteq M(R').
\]
Therefore, if a permanental minor value not belonging to~$S$~appears after an expansion, it remains present in all subsequent expansions. Thus, this branch can be discarded.

Additionally, expanding the permanent of $R'(1,n)$ along its last row gives $b$ times the permanent of an upper triangular matrix with all diagonal entries equal to $1$. Hence,
\[
\operatorname{per}R'(1,n)=b.
\]
It follows that~$b\in M(R')$. Therefore, if $M(R')\subseteq S$, then $b\in S$. Moreover, the matrix obtained by deleting the last row and the last column of $R'$ is $[C\mid u]$. If $u=0$, the permanent of $[C\mid u]$ is $0$, which contradicts $M(R')\subseteq S$ and $0\notin S$. Therefore, for $M(R')\subseteq S$ to hold, it is necessary that $b\in S$ and $u\neq 0$.

If the $i$-th row of the current matrix~$R$ satisfies~$w_i=0$ and the $i$-th row and some column~$j$ among the first~$n-1$ columns form a contractible position, then, since~$w_i=v_i+bu_i=0$, $b>0$, and~$u_i,v_i\geqslant0$, we have~$u_i=v_i=0$. Therefore, in all subsequent expansions, the entries of the $i$-th row in the newly added columns remain zero. On the other hand, in each expansion, the entries of the newly added row in the first~$n-1$ columns of the original matrix are all zero. Thus, neither the $i$-th row nor the $j$-th column gains any new nonzero entries, and the zero entry at the opposite corner of the original contractible position remains unchanged. Consequently, the $i$-th row and the $j$-th column still contain exactly two~ones each, and the original contractible position is preserved throughout all subsequent expansions. Therefore, no matrix obtained along this branch can be noncontractible, and this branch can be discarded.

For each possible value of $\operatorname{per}B$ in $S+S$, we start with the $1\times 1$ matrix $(\operatorname{per}B)$ and use Maple 2025 to successively expand the matrix according to~\eqref{eq:app_expansion}, increasing its order by one at each step. For each matrix that passes the screening, we continue the expansion and record the sets of permanental minors of the noncontractible $(0,1)$-matrices among them.
Table~\ref{tab:app_maple_results} lists the computational results for each starting value. Here, \texttt{maxOrder} denotes the maximum order of the matrices that pass the screening, and \texttt{maximalSets} denotes the family of all inclusion-maximal sets among the recorded sets of permanental minors.

\begin{table}[H]
\centering
\small
\caption{Finite enumeration results for the set~$S=\{1,2,3,4,7\}$}
\label{tab:app_maple_results}
\renewcommand{\arraystretch}{1.2}
\begin{tabular}{c|c|l}
\hline
$\operatorname{per}B$
&
$\texttt{maxOrder}$
&
$\texttt{maximalSets}$
\\ \hline
$2$  & $2$  & $\bigl\{\{1\}\bigr\}$\\
$3$  & $4$  & $\bigl\{\{1,2\}\bigr\}$\\
$4$  & $6$  & $\bigl\{\{1,2,3,4\}\bigr\}$\\
$5$  & $8$  & $\bigl\{\{1,2,3,4\}\bigr\}$\\
$6$  & $8$  & $\bigl\{\{1,2,3,4\}\bigr\}$\\
$7$  & $6$  & $\bigl\{\{1,2,3,4\}\bigr\}$\\
$8$  & $10$ & $\bigl\{\{1,4,7\},\{1,2,3,4\}\bigr\}$\\
$9$  & $10$ & $\bigl\{\{1,2,4,7\}\bigr\}$\\
$10$ & $7$  & $\bigl\{\{1,3,7\}\bigr\}$\\
$11$ & $5$  & $\varnothing$\\
$14$ & $2$  & $\varnothing$\\
\hline
\end{tabular}
\end{table}

Table~\ref{tab:app_maple_results} shows that, starting from each initial value and successively increasing the order, no matrix of order $11$ passes the screening. Therefore, the enumeration terminates. If there existed a noncontractible $(0,1)$-matrix $B$ satisfying $M(B)=S$, then, by the expansion method and the screening conditions described above, its set of permanental minors, namely $S$, would necessarily be recorded. Consequently, $S$ must appear among the inclusion-maximal sets listed in the table. However, all the inclusion-maximal sets listed in the table are proper subsets of $S$. Therefore, the computational results show that there is no noncontractible $(0,1)$-matrix $B$ satisfying $M(B)=M(Z)$, that is, the conclusion of Problem~3 does not always hold.

\medskip
\noindent\textbf{Maple Program for Verifying the Counterexample to Problem~3}

\noindent
The following program first computes the permanent of~$Z$~and all its permanental minors, and then, for each possible value of~$\operatorname{per}B$~in~$S+S$, successively expands the matrices, increasing their order by one at each step. The computational results are shown in Table~\ref{tab:app_maple_results}.

\begin{lstlisting}[
    basicstyle=\ttfamily\footnotesize,
    columns=fullflexible,
    keepspaces=true,
    breaklines=true,
    showstringspaces=false
]
S := {1,2,3,4,7}:

Z := Matrix([
    [1,1,0,0,0,0],
    [1,1,1,0,0,0],
    [0,0,1,1,0,0],
    [0,1,0,1,1,1],
    [0,0,1,1,1,0],
    [1,0,0,0,0,1]
]):

minorMatrix := Matrix(6, 6, (i,j) ->
    LinearAlgebra:-Permanent(
        LinearAlgebra:-DeleteColumn(
            LinearAlgebra:-DeleteRow(Z,i), j
        )
    )
):

permanentZ := LinearAlgebra:-Permanent(Z):
minorSet := {seq(seq(minorMatrix[i,j], j=1..6), i=1..6)}:

print(permanentZ, minorMatrix, minorSet);

if permanentZ <> 8 or minorSet <> S then
    error "Witness check failed";
end if:

PermanentOfRows := proc(rows::list)
    option cache(8192);
    return LinearAlgebra:-Permanent(Matrix(rows));
end proc:

# If complete is false, inspect only rows with zero last entry.
Contractible := proc(A::list, complete::boolean)
    local n, ids, i, k, j, r, cols, rows;

    n := nops(A);
    ids := [seq(k, k=1..n)];

    for i from 1 to n do
        if not complete and A[i][n] <> 0 then
            next;
        end if;

        cols := select(k -> evalb(A[i][k] <> 0), ids);
        if nops(cols) <> 2 then
            next;
        end if;

        for k from 1 to 2 do
            j := cols[k];
            rows := select(r -> evalb(A[r][j] <> 0), ids);

            if nops(rows) = 2 then
                r := rows[1] + rows[2] - i;
                if A[r][cols[3-k]] = 0 then
                    return true;
                end if;
            end if;
        end do;
    end do;

    return false;
end proc:

# f[i] is the minor obtained by deleting row i and the last column.
# vals is the set of all permanental minor values of A.
SearchExtensions := proc(A::list, f::list, vals::set,
                         permanentValue::posint, S::set)
    local n, i, j, b, ids, eligible, H, u, top, B,
          bottom, child, deepest, found;

    n := nops(A);

    if n >= 11 then
        error "A surviving branch reached order 11 for permanent %1",
              permanentValue;
    end if;

    deepest := n;
    found := {};

    if max(seq(A[i][n], i=1..n)) <= 1
       and not Contractible(A,true) then
        found := {vals};
    end if;

    ids := {seq(i, i=1..n)};

    for b in S do
        if not ({seq(b*f[i], i=1..n)} subset S) then
            next;
        end if;

        eligible := select(i -> evalb(A[i][n] >= b), ids);

        for H in combinat[powerset](eligible) do
            if H = {} then
                next;
            end if;

            if not member(add(f[i], i in H),S)
               or not member(permanentValue-b*add(f[i], i in H),S) then
                next;
            end if;

            u := Vector(n);
            for i in H do
                u[i] := 1;
            end do;

            top := [seq(
                [seq(A[i][j], j=1..n-1),
                 u[i], A[i][n]-b*u[i]],
                i=1..n
            )];

            B := [op(top), [seq(0, j=1..n-1), 1, b]];

            if Contractible(B,false) then
                next;
            end if;

            bottom := {seq(
                PermanentOfRows(
                    [seq(subsop(j=NULL,top[i]), i=1..n)]
                ),
                j=1..n-1
            )};

            if not (bottom subset S) then
                next;
            end if;

            child := SearchExtensions(
                B, [op(f),add(f[i], i in H)],
                vals union {seq(b*f[i], i=1..n)} union bottom
                     union {add(f[i], i in H),
                            permanentValue-b*add(f[i], i in H)},
                permanentValue, S
            );

            deepest := max(deepest, child[1]);
            found := found union child[2];
        end do;
    end do;

    return [deepest, found];
end proc:

VerifyMinorSet := proc(S::set)
    local x, y, permanentValues, permanentValue,
          data, maximalSets, F, G;

    permanentValues := sort(convert(
        {seq(seq(x+y, y in S), x in S)}, list
    ));

    for permanentValue in permanentValues do
        data := SearchExtensions(
            [[permanentValue]], [1], {1}, permanentValue, S
        );

        if member(S,data[2]) then
            error "A noncontractible realization was found for permanent %1",
                  permanentValue;
        end if;

        maximalSets := data[2];
        for F in data[2] do
            for G in data[2] do
                if F <> G and (F subset G) then
                    maximalSets := maximalSets minus {F};
                    break;
                end if;
            end do;
        end do;

        printf("per B=%d  maxOrder=%d  maximalSets=%a\n",
               permanentValue, data[1], maximalSets);
    end do;

    printf("PASS: no noncontractible matrix realizes %a.\n", S);
    return NULL;
end proc:

VerifyMinorSet(S);
\end{lstlisting}

\end{document}